\documentclass{amsart}
\usepackage{amsmath,amssymb,amsthm,url,amsrefs}
\usepackage[a4paper,margin=14mm]{geometry}
\usepackage{lineno}
\usepackage[T1]{fontenc}
\usepackage{lmodern,listings}
\newtheorem*{theorem}{Theorem}
\DeclareMathOperator{\supp}{supp}
\DeclareMathOperator{\Frac}{Frac}
\newcommand{\Z}{\mathbb Z}
\newcommand{\F}{\mathbb F}
\newcommand\OO{{\mathcal O}}
\newcommand\OS{{\mathcal S}}

\title[Twisted-unitary units for the Promislow group]{Twisted-unitary units in the integral group ring of the Promislow group}
\author{Laurent Bartholdi}
\author{Roman Mikhailov}
\date{December 3, 2026}
\thanks{The authors gratefully acknowledge support from SNSF Advanced Grant TMAG-2\_216487/1}
\begin{document}


\maketitle

A problem of Higman~\cite{higman:units}, and a conjecture (falsely!) attributed to Kaplansky~\cite{kaplansky:problemrings2} assert that a group ring $R[G]$ has only $R^\times G$ as units as soon as $G$ is torsion-free. Gardam~\cite{gardam:units} gave a first counterexample in $\F_2[P]$, for $P$ a 3d crystallographic group known as the \emph{Promislow group},
\begin{equation}\label{eq:P}
  P=\langle a,b\mid a^{-1}b^2a=b^{-2},\; b^{-1}a^2b=a^{-2}\rangle.
\end{equation}
This was then extended to other rings~\cites{murray:units,gardam:unitsc}, and finally to $R=\Z$, the ``ring to rule them all'' \cites{oneill,tolkien:lotr}.

We may extend Higman's question by asking for \emph{twisted-}unitary units~\cite{bartholdi:units}: write $*$ for the anti-involution of $R[G]$ induced by $g\mapsto g^{-1}$. It is too much to ask for a unit $\alpha=\sum\alpha_g g\in\Z[G]^\times$ with $\alpha^*\alpha=1$, since the coefficient of $1$ in $\alpha^*\alpha$ is $\sum\alpha_g^2=1$ so $\alpha\in\pm G$; but we may ask whether there is a non-trivial unit $\alpha$ with $\alpha^*\alpha^\phi=1$ for a ring automorphism $\phi$. This note shows that this is the case, uniformly in the coefficient ring:
\begin{theorem}
  For the involution $\phi$ of $\Z[P]$ given by $a^\phi=ba^{-1}b$ and $b^\phi=-b$, there is a unit $\alpha\in\Z[P]$ with support of size $1\,087$ satisfying
  \[\alpha^*=(\alpha^\phi)^{-1}.\]
  For every ring $R$, for example $R=\F_p$, the image of $\alpha$ in $R[P]$ is a non-trivial twisted-unitary unit.
\end{theorem}

\section{Proof}
In the spirit of~\cite{oneill}, our unit is a commutator with cancelling denominators; but we write it so that all computations take place in $\Z[P]$. Contrary to previous methods, this one does not rely on a SAT solver to discover the unit.

Put $c=ab$, $x=a^2$, $y=b^2$ and $z=c^2$. The last three generate a normal free abelian subgroup of rank three, with transversal $1,a,b,c$; conjugation by each of $a,b,c$ fixes its square and inverts the other two of $x,y,z$. Thus $\OO=\Z[P]$ is a free left and right module with basis $1,a,b,c$ over the domain $\OS=\Z[x^{\pm1},y^{\pm1},z^{\pm1}]$. For $\eta\in\OO$ we write $\eta=\eta_1+\eta_aa+\eta_bb+\eta_cc$ with $\eta_1,\dots,\eta_c\in\OS$, and call $\eta_aa+\eta_cc$ its odd part. Left multiplication on the free right $\OS$-module $\OO$ embeds $\OO$ in the $4\times4$ matrices over $\Frac(\OS)$, among which a left inverse is a two-sided inverse.

\renewcommand\dagger{{*\phi}}
The elements $ba^{-1}b$ and $-b$ have squares $ba^{-1}ya^{-1}b=by^{-1}x^{-1}b=x$ and $y$, and invert $y$ and $x$ respectively, so $\phi$ is a well-defined endomorphism fixing $x,y$. Since $a^{\phi^2}=(-b)(b^{-1}ab^{-1})(-b)=a$, it is an involution. It sends group elements to signed group elements, so it commutes with $*$, and $\eta\mapsto\eta^\dagger$ is an anti-involution of $\OO$; we seek $\alpha\in\OO$ with $\alpha\alpha^\dagger=\alpha^\dagger\alpha=1$. Note $b^\dagger=-b^{-1}$ and $y^\dagger=y^{-1}$; and since $c^\phi=-ba^{-1}y=-c^{-1}$, also $c^\dagger=-c$ and $z^\dagger=z$. We shall use repeatedly:
\begin{equation}\label{eq:star}
 \text{if $\eta^\dagger\eta=\sigma$ with $\sigma\in\OS\setminus\{0\}$ central, then $\eta\eta^\dagger=\sigma$, and $\eta$ cancels on both sides,}
\end{equation}
since $\sigma^{-1}\eta^\dagger$ is a left, hence two-sided, inverse of $\eta$ among matrices.

\subsection*{Construction}
Set $\theta=y+y^{-1}$ and $\mu=1+z+z^{-1}$, which are central, and $\gamma=c+c^{-1}$. Since $c^\dagger=-c$ and $c$ inverts $y$, both $\gamma$ and $y^{-1}\gamma$ are skew-adjoint with square $\mu+1$, so in either order
\[
 (1+\gamma)^\dagger(1+\gamma)=(1+y^{-1}\gamma)^\dagger(1+y^{-1}\gamma)=-\mu.
\]
Set $\omega=c^3+c^{-3}b$, $\delta=1-b$ and $\rho=\omega\delta$. Since $b^{-1}z^{-3}b=z^3$,
\[
 \omega^\dagger\omega=(-c^3+b^{-1}c^{-3})(c^3+c^{-3}b)=b^{-1}-b=\delta\delta^\dagger=\delta^\dagger\delta,\quad\text{so}\quad\rho^\dagger\rho=(b^{-1}-b)^2=\theta-2.
\]
Modulo $\mu$ we have $c^{-3}\equiv c^3$, because $c^{-3}-c^3=(c^{-1}-c)\mu$; so $\rho\equiv c^3(1-y)$. Using $(1+y^{-1}\gamma)c^3=c^3(1+y\gamma)$ and $(1+y\gamma)(1-y)=(1-y)(1-\gamma)$,
\[
 (1+y^{-1}\gamma)\rho(1+\gamma)\equiv c^3(1-y)(1-\gamma^2)=-c^3(1-y)\mu\equiv0\pmod\mu.
\]
Hence $\kappa=\mu^{-1}(1+y^{-1}\gamma)\rho(1+\gamma)$ lies in $\OO$, and $\kappa^\dagger\kappa=-\mu^{-1}(1+\gamma)^\dagger\rho^\dagger\rho(1+\gamma)=\theta-2$; so $\kappa\kappa^\dagger=\theta-2$ by~\eqref{eq:star}.

Set $\beta=b+b^{-1}$, so that $\beta^\dagger=-\beta$, $\beta^2=\theta+2$ and $b^3+b^{-3}=(\theta-1)\beta$. Then
\[
 \xi_0=(\beta-1)(1+b^3+b^{-3})=\theta^2+\theta-3-(\theta-2)\beta,\qquad
 \xi_0^\dagger=(-\beta-1)(1-b^3-b^{-3})=\theta^2+\theta-3+(\theta-2)\beta,
\]
and $\xi_0\xi_0^\dagger=\xi_0^\dagger\xi_0=(1-\beta^2)(1-(b^3+b^{-3})^2)=(y+1+y^{-1})(y^3+1+y^{-3})=y^{-4}+y^{-3}+\dots+y^4=:\nu$. Set
\[
 \xi=\theta^2+\theta-3-\kappa^\dagger\beta\kappa.
\]
As $\kappa\kappa^\dagger=\theta-2$, we get $\kappa\xi=\xi_0\kappa$ and $\kappa\xi^\dagger=\xi_0^\dagger\kappa$. Thus $\kappa\xi^\dagger\xi=\nu\kappa$, so $\xi^\dagger\xi=\nu$ by cancelling $\kappa$, and $\xi\xi^\dagger=\nu$ by~\eqref{eq:star}. Finally set
\[
 \alpha=1+y^4(y-1)(\xi_aa+\xi_cc)\xi^\dagger.
\]

\subsection*{Unitarity}
The elements $y^9a$ and $b$ satisfy the defining relations, so there is an automorphism $\eta\mapsto\eta^\tau$ of $\OO$ with $a^\tau=y^9a$ and $b^\tau=b$. It fixes $\OS$ and $b$, so $\eta^\tau=\eta_1+\eta_bb+y^9(\eta_aa+\eta_cc)$; and it commutes with $\dagger$, as $(a^\tau)^\dagger=b^{-1}ab^{-1}y^{-9}=b^{-1}y^9ab^{-1}=(a^\dagger)^\tau$. Since $\nu y^4(y-1)=y^9-1$,
\[
 \nu\alpha=\xi\xi^\dagger+(y^9-1)(\xi_aa+\xi_cc)\xi^\dagger=\xi^\tau\xi^\dagger,
\]
so $\nu^2\alpha^\dagger\alpha=\xi(\xi^\dagger\xi)^\tau\xi^\dagger=\nu^2$. Hence $\alpha^\dagger\alpha=1$, and $\alpha\alpha^\dagger=1$ by~\eqref{eq:star}. Since $\tau$ is conjugation by $y^4(1+y)$ and $\xi^\dagger=\nu\xi^{-1}$, we have $\alpha=\xi^\tau\xi^{-1}$, the commutator of $y^4(1+y)$ and $\xi$.

\subsection*{Non-triviality}
The Sage code below shows that $219$ coefficients of $\alpha$ are $\pm1$; they remain nonzero in every ring, so the image of $\alpha$ in $R[P]$ is not in $R^\times P$ for any ring $R$. We also give a proof by hand.

For $w\in\{x,y,z\}$ the subgroup $\langle w\rangle$ is normal, and reducing modulo $w-1$, that is, mapping to $\Z[P/\langle w\rangle]$, amounts to setting $w=1$ in the coordinates $\eta_1,\eta_a,\eta_b,\eta_c$.

\emph{Modulo $z-1$}, we have $c^2\equiv1$, $\gamma\equiv2c$, $\omega\equiv c(1+b)$ and $\rho\equiv c(1-y)$, so $(1+y^{-1}\gamma)\rho(1+\gamma)\equiv(1-y^{-1})(c-2)(1+2c)\equiv-3(1-y^{-1})c$. As $\mu\equiv3$, we get $\kappa\equiv(y^{-1}-1)c$, so $\kappa^\dagger\beta\kappa$ lies in the coset of $cbc$, which is $b$; hence $\xi_1\equiv\theta^2+\theta-3=y^2+y-1+y^{-1}+y^{-2}$.

\emph{Modulo $x-1$}, we have $a^2\equiv1$, $ac\equiv b$, $ba\equiv yz^{-1}c$, $bc\equiv z^{-1}a$, $ca=y^{-1}zb$ and $cb=y^{-1}a$. Hence $b\gamma\equiv(1+z^{-1})a$, $\gamma b=y^{-1}(1+z^{-1})a$ and $a\gamma\equiv(1+z)b$, and a short computation, in which the two odd terms cancel, gives $(1+y^{-1}\gamma)^\dagger\beta(1+y^{-1}\gamma)\equiv-\mu\beta$. Also $\omega=zc+y^{-1}z^{-2}a$, $\omega^\dagger\equiv-zc+y^{-1}za$ and $b\omega\equiv zc+z^{-2}a$, so $\omega^\dagger b\omega\equiv(y^{-1}-1)z^3$; as $\beta=(1+y^{-1})b$ and $\omega$ inverts $y$, this gives $\rho^\dagger\beta\rho\equiv(y^{-1}-y)\zeta$ with $\zeta=\delta^\dagger z^3\delta=z^3-z^{-3}+(y^{-1}z^{-3}-z^3)b$. Therefore
\[
 \mu^2(\theta^2+\theta-3-\xi)=(\mu\kappa)^\dagger\beta\,\mu\kappa\equiv\mu(1-\gamma)(y-y^{-1})\zeta(1+\gamma).
\]
Since $\gamma$ commutes with $z$ and anticommutes with $y-y^{-1}$, the odd part of the right-hand side is that of $\mu(y-y^{-1})(\zeta\gamma+\gamma\zeta)$, and
\[
 \zeta\gamma+\gamma\zeta\equiv(1+z^{-1})(z^{-3}-z^3)\bigl((1+y^{-1})a-2c\bigr).
\]
Cancelling $\mu^2$, and using $z^3-z^{-3}=\mu(z-z^{-1})(z-1+z^{-1})$, we get
\[
 \xi_a\equiv(y-y^{-1})(1+y^{-1})(1+z^{-1})(z-z^{-1})(z-1+z^{-1}).
\]

Now let $R$ be a ring. The right-hand sides above are products of Laurent polynomials whose extreme coefficients are $\pm1$, so they remain nonzero over $R$; hence the images of $\xi_1$ and $\xi_a$ over $R$ are nonzero. Suppose the image of $\alpha$ in $R[P]$ equals $rg$ with $r\in R^\times$ and $g\in P$. Since $\alpha\equiv1$ modulo $y-1$, we get $r=1$ and $g=y^k$ for some $k\in\Z$. From $\nu\alpha=\xi^\tau\xi^\dagger$ and $\xi^\dagger\xi=\nu$ we get $\alpha\xi=\xi^\tau$, so $y^k\xi_1=\xi_1$ and $y^k\xi_a=y^9\xi_a$ over $R$. As $y^m-1$ is not a zero divisor for $m\ne0$, the first gives $k=0$ and the second $k=9$, a contradiction.

\subsection*{Support}
A direct expansion gives $\#\supp(\kappa)=20$, $\#\supp(\xi)=183$ and $\#\supp(\alpha)=1\,087$. The following Sage code checks this, as well as $\kappa^\dagger\kappa=\theta-2$; it computes $\alpha$ as $\xi^\tau\xi^{-1}$, realizing $\tau$ as conjugation by $y^4(1+y)$.
\begin{lstlisting}
F.<x,y,z> = FractionField(PolynomialRing(ZZ, 'x,y,z'))
A = matrix(F, [[0,1,0,0],[x,0,0,0],[0,0,0,y/(x*z)],[0,0,z/y,0]])
B = matrix(F, [[0,0,1,0],[0,0,0,1],[y,0,0,0],[0,1/y,0,0]])
assert A^-1*B^2*A == B^-2 and B^-1*A^2*B == A^-2
I = identity_matrix(F, 4); Y = B^2; C = A*B; Z = C^2; g = C + C^-1; mu = I + Z + Z^-1
k = mu^-1*(I + Y^-1*g)*(C^3 + C^-3*B)*(I - B)*(I + g)
kd = mu^-1*(I - g)*(I + B^-1)*(-C^3 + B^-1*C^-3)*(I - Y^-1*g) # adjoint of k
t = Y + Y^-1; assert kd*k == t - 2*I
xi = t^2 + t - 3*I - kd*(B + B^-1)*k; s = Y^4*(I + Y)
alpha = (s*xi*s^-1*xi^-1)[0]
assert all(len(f.denominator().monomials()) == 1 and abs(f.denominator().lc()) == 1 for f in alpha)
print(sum(len(f.numerator().monomials()) for f in alpha)) # 1087
print(sum(abs(c) == 1 for f in alpha for c in f.numerator().coefficients())) # 219
\end{lstlisting}

\section*{Acknowledgment of AI use}
The simplification of the argument and the writing of this text were assisted by ChatGPT~6.2 Astra and Claude Opus~5.5. The authors take full responsibility for the text.

\end{document}